\documentclass[11pt]{amsart}
\usepackage{amsmath,amssymb,amsthm}
\usepackage[margin=1.2in]{geometry}
\usepackage[hidelinks]{hyperref}

\newtheorem{theorem}{Theorem}
\newtheorem{lemma}[theorem]{Lemma}
\newcommand{\del}{\delta}

\title{The minimum-degree threshold for a \(4\)-block}
\author{Weiming Kong}
\date{December 2026}
\begin{document}
\begin{abstract}
A \(4\)-block of a graph is an inclusion-maximal set of at least four vertices that cannot be separated pairwise by deleting at most three other vertices. We prove that every nonempty finite simple graph of minimum degree at least four contains a \(4\)-block. The bound is sharp, as witnessed by \(K_{3,3}\). This determines the case \(k=4\) of the minimum-degree problem for \(k\)-blocks posed by Carmesin, Diestel, Hamann and Hundertmark and reiterated by Devine. The proof reduces the problem to a \(3\)-connected graph with at most two adjacent exceptional vertices, using minimal fragments of small vertex cuts. Clique gluing and contractible edges handle the exceptional vertices.
\end{abstract}
\maketitle

\section{Introduction}
All graphs in this note are finite and simple. Two distinct vertices \(x,y\) of a graph \(G\) are called \emph{inseparable} in this paper if no set \(S\subseteq V(G)\setminus\{x,y\}\) with \(|S|\leq 3\) puts \(x\) and \(y\) into different components of \(G-S\). A set of vertices is inseparable if all its pairs are inseparable; a \(4\)-block is a maximal inseparable set of size at least four. This is a condition in the ambient graph, not on the connectivity of the induced subgraph.

More generally, let \(\del_k\) denote the least integer \(d\) such that every nonempty graph \(G\) with minimum degree \(\del(G)\geq d\) contains a \(k\)-block. Carmesin, Diestel, Hamann and Hundertmark posed the determination of \(\del_k\) in \cite[Problem~2]{CDHH}. Devine, in \cite[Theorem~1.1]{Devine}, established a sharp average-degree bound for forcing \(k\)-blocks, which implies \(\del_k\leq 2k-3\) for \(k\geq 3\). The minimum-degree problem for \(k\geq4\) remains the subject of \cite[Problem~7.1]{Devine}. Here we settle its first case.

\begin{theorem}\label{thm:main}
Every nonempty graph of minimum degree at least four contains a \(4\)-block. Consequently \(\del_4=4\).
\end{theorem}

The upper bound is the assertion to be proved. For the lower bound, consider \(K_{3,3}\). Any two vertices in the same part can be separated by deleting the three vertices in the other part, while any four vertices contain two from the same part. Thus this cubic graph has no \(4\)-block, so \(\del_4\geq4\), consistently with the earlier lower bound in \cite[Proposition~4.8 and Example~6]{CDHH}. It remains to establish the upper bound without assuming any connectivity of \(G\).

We use two known results. By \cite[Theorem~4.6]{CDHH}, a \(3\)-connected graph with minimum degree at least four has an inseparable set of size at least five. Indeed, the theorem applies with connectivity parameter three; if the entire graph is the block in that theorem, its order is at least five. We also use Halin's contractible-edge theorem \cite{Halin}, in the following form (see \cite[Lemma~1.3]{EMS}): if \(J\) is \(3\)-connected, \(|V(J)|>4\), and \(u\) has degree three, then some edge incident with \(u\) can be contracted, with loops and parallel edges suppressed, preserving \(3\)-connectivity. In such a graph an edge \(uv\) is contractible if and only if no separating set of three vertices contains both \(u\) and \(v\) \cite[Fact~1.1]{EMS}. For completeness, a cut of at most two vertices after contraction must contain the contracted vertex, since otherwise contracting a surviving edge cannot disconnect the graph. Its inverse image would be a cut of at most three vertices containing \(u,v\); conversely a three-vertex cut containing them becomes a two-vertex cut after contraction.

\section{A local result for two exceptional vertices}

\begin{lemma}\label{lem:local}
Let \(J\) be a \(3\)-connected graph.
\begin{enumerate}
\item If every vertex except possibly a specified vertex \(u\) has degree at least four, then \(J\) has an inseparable four-set avoiding \(u\).
\item If \(u,v\) are adjacent and every other vertex of \(J\) has degree at least four, then \(J\) has an inseparable four-set not containing both \(u,v\). If both \(u,v\) have degree three, the set may be chosen to avoid both.
\end{enumerate}
\end{lemma}

\begin{proof}
We first describe a useful operation. Suppose \(T\) is a triangle of \(J\) containing all its vertices of degree three. Make a graph \(J^*\) by identifying the two copies of \(T\) in two otherwise disjoint copies of \(J\). Each original degree-three vertex has two neighbors in \(T\) and at least one neighbor in the private part of each copy, so \(\del(J^*)\geq4\). Deleting at most two vertices leaves each copy connected and a common vertex of \(T\) surviving, whence \(J^*\) is \(3\)-connected. The known result from \cite{CDHH} gives an inseparable set of at least five vertices in \(J^*\).

The vertices in the private parts of the two copies are separated by \(T\). An inseparable set therefore lies in one copy, including any of its vertices on \(T\). The inseparability of pairs in a single copy is exactly their inseparability in \(J^*\): after deleting vertices in that copy, an excursion into the other copy between surviving vertices of \(T\) can be replaced by an edge of the surviving clique. This equivalence implies that the set of at least five is inseparable in \(J\). In \(J\), a vertex of degree three cannot be in an inseparable set of five: it has a nonneighbor in such a set, and deleting its three neighbors separates the pair. Thus the operation supplies an inseparable five-set in \(J\) avoiding every degree-three vertex.

If there are no vertices of degree three, we can take an inseparable five-set in \(J\) and discard a specified vertex if necessary. If there is exactly one degree-three vertex \(u\) and it lies on a triangle, apply the operation just described. If \(u\) lies on no triangle, choose an incident contractible edge \(ua\) by Halin's theorem. There is a vertex of degree at least four, so \(|V(J)|>4\). The ends of \(ua\) have no common neighbor. Thus all other vertex degrees remain unchanged on contraction, and the merged vertex has degree
\[
d_J(u)+d_J(a)-2\geq5.
\]
The contracted graph is \(3\)-connected and of minimum degree at least four. It has an inseparable five-set. Discard its merged vertex if present to obtain at least four vertices, which are inseparable in \(J\). To justify the last claim, a separator in \(J\) of two surviving vertices distinct from \(u,a\) maps to a separator in the contracted graph: if it contains an endpoint use the merged vertex instead; if it contains neither, contracting the surviving edge cannot join different components. The number of deletions does not increase. This proves the first assertion and also the second if at most one port has degree three.

Suppose now that the two adjacent ports \(u,v\) have degree three. If they have a common neighbor, they lie on a triangle and the first operation applies. If they have no common neighbor and \(uv\) is contractible, the preceding contraction argument applies with merged degree \(3+3-2=4\). Hence only the case of adjacent degree-three vertices \(u,v\), without a common neighbor, for which \(uv\) is noncontractible, remains.

There is a three-vertex cut \(\{u,v,w\}\) in this case. By \(3\)-connectivity each component of its complement has a neighbor of each cut vertex. Each of \(u,v\) has just two incident edges other than \(uv\). It follows that there are exactly two components, denoted \(C,D\), that neither \(uw\) nor \(vw\) is an edge, and that each of \(u,v\) has exactly one neighbor in each component.

Form \(J_C\) from the induced graph on \(C\cup\{u,v,w\}\) by adding \(uw\) and \(vw\). It is \(3\)-connected: after any at most two deletions, paths between surviving vertices of \(J_C\) in \(J\) can be shortened across excursions into \(D\), using edges of the surviving cut clique. All vertices of \(C\) keep their degrees, which are at least four. The vertices \(u,v\) have degree three in \(J_C\), and \(w\) has degree at least three. Thus all degree-three vertices of \(J_C\) lie on the triangle \(\{u,v,w\}\). The clique-gluing operation gives an inseparable set of at least five in \(J_C\) avoiding \(u,v\). If necessary discard \(w\), retaining an inseparable set of at least four vertices in \(C\).

We check that these vertices are inseparable in \(J\). Suppose that \(S\), of size at most three and avoiding a queried pair in \(C\), separates the pair in \(J\). If \(S\) does not intersect \(D\), every surviving cut vertex has a surviving neighbor in the connected graph \(D\). Therefore any added cut-clique edge joins vertices already connected outside \(C\) in \(J-S\), and the restriction of \(S\) to \(J_C\) still separates the pair. If \(S\) does intersect \(D\), take the restriction to \(J_C\) and add \(w\) if it is not already present. This uses no more vertices than \(S\), avoids the queried pair, and removes both added edges. A path surviving these deletions in \(J_C\) would be a path surviving \(S\) in \(J\), a contradiction. Both cases are impossible. This proves the second assertion.
\end{proof}

\section{Reduction to the local lemma}

\begin{proof}[Proof of Theorem~\ref{thm:main}]
Let \(G\) be a nonempty graph of minimum degree at least four, and let \(G_0\) be a connected component. If \(G_0\) has no cut vertex, set \(H=G_0\), with no marked vertex. Otherwise choose, among all components of \(G_0-a\) as \(a\) ranges over cut vertices, a component \(C_0\) of minimum order, and put \(H=G_0[C_0\cup\{a\}]\). Mark \(a\) if its degree in \(H\) is less than four. Every vertex of \(C_0\) keeps all its incident edges.

The graph \(H\) is \(2\)-connected and has minimum degree at least four except possibly at the marked vertex. Indeed, \(H-a=C_0\) is connected, and if some \(x\in C_0\) were a cut vertex of \(H\), a component of \(H-x\) not containing \(a\) would also be a component of \(G_0-x\), smaller than \(C_0\). The minimum degree of private vertices ensures \(|V(H)|\geq 5\). If \(H\) is \(3\)-connected, Lemma~\ref{lem:local}(1), or the known result when there is no marked vertex, already gives the desired inseparable four-set.

Suppose instead that \(H\) is not \(3\)-connected. Choose a separating pair \(\{u,v\}\) and a component \(C\) of \(H-\{u,v\}\) of minimum order among all such components that avoid the marked vertex, if any. At least one such component exists for every separating pair. Let
\[
 J=H[C\cup\{u,v\}]+uv,
\]
where the edge \(uv\) is added only if it is absent. Every vertex of \(C\) has all its neighbors in \(J\), and hence has degree at least four. Also every component of \(H-\{u,v\}\) has a neighbor of both \(u\) and \(v\), by \(2\)-connectivity of \(H\).

We claim that \(J\) is \(3\)-connected. It has at least five vertices because a vertex of \(C\) has degree at least four. If deleting a set \(S\) of at most two vertices disconnects \(J\), its surviving ports are in the same component, since they are adjacent. If both are deleted, \(J-S=C\) is connected. Otherwise take a component \(C'\) of \(J-S\) with no surviving port. It is also a component of \(H-S\), because \(C\) has no neighbor outside \(C\cup\{u,v\}\). A vertex outside \(C\cup\{u,v\}\) survives, so \(H-S\) is disconnected, and by \(2\)-connectivity \(S\) is a separating pair of \(H\). Since \(S\neq\{u,v\}\), it meets \(C\), making \(C'\) a smaller component that avoids the marked vertex. This contradicts the choice of \(C\).

By Lemma~\ref{lem:local}(2), \(J\) has an inseparable four-set \(X\) not containing both ports. We prove that it is inseparable in \(H\). Suppose that a set \(S\) of at most three vertices separates a pair of \(X\) in \(H\), avoiding that pair. If \(uv\) is already an edge of \(H\), the restriction of \(S\) to \(J\) suffices to separate it in \(J\). The same is true if a port is removed by \(S\), or if a path between the ports with interior outside \(C\cup\{u,v\}\) survives \(S\), since in that situation a traversal of the proxy edge can be replaced by the surviving path.

In the remaining case both ports survive and no such exterior path survives. Before deleting \(S\), such a path exists through any other component of \(H-\{u,v\}\), since it meets both ports. Thus \(S\) contains at least one vertex outside \(J\). Restrict \(S\) to \(J\) and use one of these saved deletions on a port that is not in the queried pair. Such a port exists because \(X\) does not contain both ports. This new set has size at most three, avoids the queried pair and deletes the proxy edge. Again it separates the queried pair in \(J\), a contradiction.

Thus \(X\) is inseparable in \(H\). An inseparable set in a subgraph is inseparable in the containing graph, by restricting any putative separator to the subgraph. Hence \(X\) is inseparable in \(G\), and it is contained in a maximal inseparable set of size at least four, a \(4\)-block. Together with the cubic example, this proves \(\del_4=4\).
\end{proof}

\section{Remarks}
The two-port exclusion in Lemma~\ref{lem:local} is important: a proxy edge joining the ports need not represent their actual inseparability in the larger graph. For example, take three internally disjoint paths of length two between a pair of nonadjacent endpoints. The three internal vertices separate the endpoints, whereas adding their direct edge makes the pair inseparable. Our argument only lifts pairs other than the pair of ports.

The theorem settles the minimum-degree problem for \(k=4\). It does not address whether the witness can be chosen to induce a connected subgraph, the question in \cite[Problem~1]{CDHH} and \cite[Problem~7.2]{Devine}, or determine \(\del_k\) for \(k\geq5\).

\section*{Research provenance and AI use}
The mathematical proof, its development and separate computational and analytic checks were carried out with OpenAI ChatGPT research agents, including GPT-6.3 Astra, under the research byline \emph{Demiuleo}. AI assistance was also used to organize and draft this manuscript. The independent checks referred to here are AI-based, not human peer review. The earlier research note, independent checking record and finite diagnostic script are publicly available at the pinned repository revision
\begin{center}
\small\url{https://github.com/Destopirow/open-math-notes/tree/0b9c7ace2863e578588052a6f6934412551265b4/minimum-degree-four-block}.
\end{center}
The finite verification is supplemental; the proof in this manuscript is analytic and does not rely on enumeration.


\begin{thebibliography}{9}
\bibitem{CDHH}
J. Carmesin, R. Diestel, M. Hamann, and F. Hundertmark,
\(k\)-Blocks: a connectivity invariant for graphs,
\emph{SIAM J. Discrete Math.} \textbf{28} (2014), 1876--1891.
Extended version: \href{https://arxiv.org/abs/1305.4557v4}{arXiv:1305.4557v4}.

\bibitem{Devine}
J. Devine, A sharp edge bound for graphs without \(k\)-blocks,
preprint, \href{https://arxiv.org/abs/2612.22879v1}{arXiv:2612.22879v1}, 2026.

\bibitem{EMS}
A. Elmasry, K. Mehlhorn, and J. M. Schmidt,
Every DFS tree of a 3-connected graph contains a contractible edge,
\emph{J. Graph Theory},
\href{https://doi.org/10.1002/jgt.21635}{doi:10.1002/jgt.21635}.
Author's manuscript: \url{https://people.mpi-inf.mpg.de/~mehlhorn/ftp/Contractible.pdf}.

\bibitem{Halin}
R. Halin, Zur Theorie der \(n\)-fach zusammenh\"angenden Graphen,
\emph{Abh. Math. Sem. Univ. Hamburg} \textbf{33} (1969), 133--164.
\href{https://doi.org/10.1007/BF02992931}{doi:10.1007/BF02992931}.
\end{thebibliography}
\end{document}